\documentclass[11pt, a4paper reqno]{amsart}

\usepackage[dvipsnames]{xcolor}
\definecolor{darkblue}{rgb}{0,0,0.7}
\definecolor{darkred}{rgb}{0.7,0,0}
\usepackage[colorlinks=true, linkcolor=darkred, citecolor=darkblue, urlcolor=blue, pagebackref=true, breaklinks=true]{hyperref}
\usepackage[capitalise]{cleveref}

\usepackage{amscd}
\usepackage{amssymb,amsmath}

\usepackage{mathrsfs}
\usepackage{graphicx}
\usepackage{enumitem}
\usepackage{mathtools}
\usepackage[utf8]{inputenc}
\usepackage{listings}
\usepackage{lipsum,eso-pic,xcolor}
\usepackage{lineno}
\usepackage{pgf,tikz}
\usepackage{caption}
\usetikzlibrary{arrows,decorations.pathmorphing,backgrounds,positioning,fit}
\usetikzlibrary{positioning}

\usetikzlibrary{trees}
\usetikzlibrary{arrows}

\usepackage{placeins}
\usepackage{relsize}
\usepackage{todonotes}
\usepackage{soul}
\usepackage{enumitem}
\usepackage{setspace}
\usepackage{wrapfig}
\usepackage{etoolbox}
\BeforeBeginEnvironment{wrapfigure}{\setlength{\intextsep}{0pt}}
\newtheorem{proposition}{Proposition}[section]
\newtheorem{lemma}[proposition]{Lemma}
\newtheorem{theorem}[proposition]{Theorem}

\newtheorem{corollary}[proposition]{Corollary}

\newtheorem{question}[proposition]{Question}

\theoremstyle{definition}
\newtheorem{remark}[proposition]{Remark}

\newtheorem{example}[proposition]{Example}

\newcommand{\reg}{{\rm reg}}

\DeclareMathOperator{\hs}{HS}
\DeclareMathOperator{\iv}{iv}

\DeclareMathOperator{\mdeg}{mdeg}

\DeclareMathOperator{\dist}{dist}

\def\K{\mathbb{K}}

\def\C{\mathscr{C}}

\def\p{\mathfrak{p}}

\def\reg{\mathrm{reg}}

\DeclareMathOperator{\Tor}{Tor}

\def\ass{\mathrm{Ass}}

\begin{document}

\title[The $v$-number of Binomial Edge Ideals of block graphs]{The $v$-number of Binomial Edge Ideal of block graphs}

\author[Kanoy Kumar Das]{Kanoy Kumar Das}
\email{kanoy.das@manipal.edu, kanoydas0296@gmail.com}
\address{Manipal Institute of Technology, Manipal Academy of Higher Education, Manipal, India}

\author[Rajiv Kumar]{Rajiv Kumar}
    \email{rajiv.kumar@iitjammu.ac.in}
    \address{Department of Mathematics, Indian Institute of Technology Jammu, J\&K, India - 181221.}

    \author[Paramhans Kushwaha]{Paramhans Kushwaha}
    \email{2022rma2004@iitjammu.ac.in}
    \address{Department of Mathematics, Indian Institute of Technology Jammu, J\&K, India - 181221.}

\keywords{ binomial edge ideal, $v$-number, Castelnuovo--Mumford regularity, multiplicity}
\subjclass[2020]{13F65, 13D40, 05E40, 13A15}

\vspace*{-0.4cm}
\begin{abstract}
In this paper, we establish an upper bound for the local $v$-number of binomial edge ideals associated with block graphs in terms of combinatorial properties of the underlying graphs. Moreover, we show that this bound is attained when the associated minimal cut set satisfies certain conditions. Thereby providing an upper bound for the $v$-number of block graphs. We answer the question raised by the authors in
\cite{Dey-Jayanthan-Saha-On-the-vnumberof-BEI-of-some-classes-of-graphs}
affirmatively by showing that, for every pair of integers
$2\leq \nu<r$, there exists a block graph $G$ satisfying
$v(J_G)=\nu \quad\text{and}\quad
\operatorname{reg}(S/J_G)=r.$ Here, $v(J_G)$ denotes the $v$-number of $J_G$, and \(\operatorname{reg}(S/J_G)\) denotes the Castelnuovo–Mumford regularity of \(S/J_G\). Furthermore, for any integers \(\nu,s\geq 1\), there exists a block graph \(G\) such that \(v(J_G)=\nu\) and \(e(S/J_G)=s\), where \(e(S/J_G)\) is the multiplicity of $S/J_G$.
\end{abstract}

\maketitle
\section{introduction}
Let $\K$ be a field and $S=\K[z_1,\ldots,z_n]=\bigoplus_{d\geq0}S_d$ be the standard graded polynomial ring in $n$ variables. For a homogeneous ideal $I$ in $S$, denote $\ass(I)$ the set of associated primes of $I$. It is a fact that for $\p\in \ass(I)$, there exists a homogeneous polynomial $f$ in $S$ such that $I:f=\p$. The \emph{$v$-number of $I$}, is defined as $$v(I):=\min\{d\geq 0: \exists f\in S_d \text{ and } \p\in \ass(I) \text{ such that } I:f=\p\}.$$  
For each $\p\in \ass(I)$, the $v$-number of $I$ at $\p$, called the \emph{local $v$-number} of $I$ at $\p$, denoted by $v_{\p}(I)$ and is defined as $v_{\p}(I):=\min\{d\geq0:\exists f\in S_d \text{ such that }I:f=\p\}$. It follows from the definition that $v(I)=\min\{v_{\p}(I):\p\in\ass(I)\}$. The study of the $v$-number of graded ideals originated in algebraic coding theory. Cooper et al. introduced this invariant in \cite{Generalized-minimum-distance-functions-and-alg-inv-of-Geramita-ideals-CSASPV} in connection with the asymptotic behavior of the minimum distance function of projective Reed–Muller-type codes. Since then, the $v$-number has attracted increasing interest in commutative algebra, leading to investigations of its properties and its connections with other algebraic invariants. 

Square-free monomial ideals are naturally associated with combinatorial structures, and their algebraic properties are closely related to the combinatorial properties of these structures, and vice versa. Considerable research has been devoted to studying the $v$-number of monomial ideals and their relations to other algebraic invariants; see \cite{A-study-of-v-no-of-some-monomial-ideals-Biswas-Mandal,The-v-number-and-CMreg-of-graphs-Civan,Simon-conjecture-and-the-n-no-of-monomial-ideals-Ficarra,The-v-number-of-edge-ideals-Jaramillo-Villarreal,The-v-number-of-monomial-ideals-Saha-Sengupta,Comparing-v-number-and-h-polynomial-Saha-VanTuyl} and their references for more on the topic. The $v$-number admits a straightforward definition; however, its explicit computation for a homogeneous ideal is generally a nontrivial problem. This becomes particularly challenging for non-monomial ideals, as the techniques developed for monomial ideals may not be directly applicable. The interplay between algebraic and combinatorial properties has motivated the extension of the study of the $v$-number from monomial ideals to binomial edge ideals associated with graphs. In this article, our aim is to study the $v$-number of the binomial edge ideal associated with block graphs. 

Let $G$ be a finite simple graph on the vertex set $[n]:=\{1,\ldots,n\}$ with the edge set $E(G)$. Consider the polynomial ring $S=\K[x_1,\ldots,x_n,y_1,\ldots,y_n]$ in $2n$ variables over a field $\K$. The \emph{binomial edge ideal} of $G$, introduced in \cite{BEIandConditionalDependance} and independently in \cite{GraphsandIdealsGeneratedbysome2-minor-Ohtani-Masahiro}, is denoted by $J_G$ and is an ideal in $S$ defined as $$J_G:=\langle [i,j]:\{i,j\}\in E(G)\rangle.$$ The algebraic properties of binomial edge ideals have been extensively studied due to their connection to algebraic statistics, particularly their appearance in the study of conditional independence statements \cite{BEIandConditionalDependance}. In contrast to the extensive literature on the algebraic properties of binomial edge ideals, their $v$-numbers remain insufficiently understood. Several investigations have been conducted on the $v$-number of binomial edge ideals; see \cite{Ambhore-Saha-Sengupta-the-vnumber-of-BEI,Dey-Jayanthan-Saha-On-the-vnumberof-BEI-of-some-classes-of-graphs,Connected-domination-in-graphs-and-v-no-of-BEI-Jaramillo-Seccia, BEI-of-crown-graphs-Kumar-Pomeroy-Tran,Liwski2026Combinatorial,The-v-no-of-BEI:minimal-cuts-and-cycle-graphs-Liwski,ShenZhu2026}. The graphs with $v$-number $1$ and $2$ has been characterzied in \cite{Ambhore-Saha-Sengupta-the-vnumber-of-BEI} and \cite{Dey-Jayanthan-Saha-On-the-vnumberof-BEI-of-some-classes-of-graphs}, respectively. Authors of \cite{Ambhore-Saha-Sengupta-the-vnumber-of-BEI} have studied the relationship between the $v$-number and the (Castelnuovo-Mumford) regularity. They showed that for the class of chordal graphs, the $v$-number of the binomial edge ideal is always bounded above by the regularity. In \cite{Dey-Jayanthan-Saha-On-the-vnumberof-BEI-of-some-classes-of-graphs}, the authors compute the $v$-number of several classes of graphs including paths and Cohen-Macaulay closed graphs. They also showed that given any pair of integers $(\nu,r)$ with $\nu\geq 1$ and $r\geq 2\nu$, there is a graph $G$ such that $v(J_G)=\nu$ and $\reg(S/J_G)=r$. They asked the following question:
\begin{question}\label{queestion about pairs}
    Given any pair of positive integers $(\nu,r)$ with $2\leq \nu\leq r$, does there exists a graph $G$ such that $v(J_G)=\nu$ and $\reg(S/J_G)=r?$
\end{question}

In this work, we compute the local $v$-number of the binomial edge ideal of block graphs. Our approach is completely different from the existing literature and uses the binomial multidegree, i.e., $\deg(x_i)=\deg(y_i)=e_i$, $1\leq i\leq n$, where $e_i$ is the standard coordinate vector of $\mathbb N^n$. \Cref{sec: preliminaries} contains the necessary background for the content of this article from graph theory and commutative algebra.  In \Cref{sec: v-number of block graphs}, we develop necessary results to study the $v$-number of binomial edge ideals of block graphs. Our study reveals that the local $v$-number of $J_G$ is completely determined by the corresponding cut set and the structure of $G$. In fact, we have the following.  

 \medskip
    \noindent
    \textbf{Theorem~~\ref{thm: local v-number of block graphs}.}
    Let $G$ be a block graph, and $T\in \C(G)$. Then 
    \[
    v_T(J_G)\leq |\iv(G\setminus T)|+2|T|-|\bigcup_{t\in T}L_t|.
    \]
    Moreover, equality holds if $N_G(t)\cap N_G(t')=\emptyset$ for all $t\neq t'\in \widetilde{T}.$

In Section \ref{sec: the pair}, we answer Question \ref{queestion about pairs} by providing block graphs for the prescribed pairs. We also construct block graphs for the prescribed $v$-number and multiplicity. More precisely, we have the following.

\medskip
    \noindent
    \textbf{Corollary~~\ref{cor: graphs for v-number and reg}.}
    For given any integers $2\leq \nu<r$, there exists a block graph $G$ such that $v(J_G)=\nu$ and $\reg(S/J_G)=r$.
    
    \medskip
    \noindent
    \textbf{Corollary~~\ref{cor: graphs for v-number and multiplicity}.}
    For any given integer $\nu,s\geq 1$, there exists a block graph $G$ such that $v(J_G)=\nu$ and $e_0(S/J_G)=s$.
\section{preliminaries}\label{sec: preliminaries}
We begin by introducing the notation and terminology from graph theory and commutative algebra that will be used throughout the article.
\subsection{Graph theory} 
A graph \(G\) is an ordered pair \((V(G),E(G))\), where the elements of \(V(G)\) are called \emph{vertices}, and \(E(G)\) is a collection of \(2\)-element subsets of \(V(G)\), whose elements are called \emph{edges}. A graph \(G\) is said to be \emph{simple} if it has neither multiple edges nor loops. A graph \(H\) is called a \emph{subgraph} of \(G\) if $V(H)\subseteq V(G) \text{ and } E(H)\subseteq E(G).$ A subgraph \(H\) of \(G\) is called an \emph{induced subgraph} of \(G\) if, for every \(i,j\in V(H)\), $\{i,j\}\in E(H) \text{ if and only if } \{i,j\}\in E(G).$ A graph \(G\) on $n$ vertices is called a \emph{clique} or a \emph{complete graph} if
\(\{i,j\}\in E(G)\) for every pair of distinct vertices \(i,j\in V(G)\), denoted by $K_n$. For $v,w\in V(G)$, we say $v$ is \emph{adjacent} to $w$ in $G$ if $\{v,w\}\in E(G)$. The collection of all adjacent vertices to $v$ in $G$ is denoted by $N_G(v)$. A vertex \(v\in V(G)\) is called a \emph{free vertex} if the
subgraph of \(G\) induced on \(N_G(v)\) is a clique; otherwise it is a \emph{internal vertex} of $G$. A vertex of degree one is called a \emph{pendant vertex}. The set of all internal vertices of $G$ is denoted by $\iv(G)$. For $v\in V(G)$, denoted the graph $G_v$ with vertex set $V(G)$ and edge set $E(G_v)=E(G)\cup\{\{i,j\}:i,j\in N_G[v]\}$. The graph $G\setminus v$ is a graph on the vertex set $V(G)\setminus\{v\}$ and edge set $E(G\setminus v)=E(G)\setminus\{\{v,w\}:w\in N_G(v)\}$. A \emph{path} $P$ of length $l$ in $G$ is a sequence $v_0,\ldots,v_l$ of non-repeating vertices in $V(G)$ such that $\{v_{i-1},v_i\}\in E(G)$ for every $1\leq i\leq l$. We denote such a path by $P:v_0,\ldots,v_l$. A path $P:v_0,\ldots,v_l$ is said to be \emph{closed} if $v_0=v_l$. We refer to a closed path as a \emph{cycle}. A cycle on $m$ vertices is denoted by $C_m$. A graph that contains no induced cycle $C_m$ for $m\geq 4$ is called a \emph{chordal}.

A \emph{block} of a graph \(G\) is a maximal connected subgraph of \(G\) that has no cut vertex. A graph \(G\) is called a \emph{block graph} if every block of \(G\) is a clique. Equivalently, a block graph is a chordal graph in which any two distinct blocks intersect in at most one vertex. It is a fact that every internal vertex of a block graph is a cut vertex.

\subsection{Binomial edge ideals and their associated primes}
Let $G$ be a graph on $[n]$ and $S=\K[x_1,\ldots,x_n,y_1,\ldots,y_n]$ be a polynomial ring, where $\K$ is a field. For each $\{i,j\}\in E(G)$, assign a polynomial $[i,j]:=x_iy_j-x_jy_i$ in $S$. The \emph{binomial edge ideal} of $G$ is denoted by $J_G$ and defined by $$J_G:=\langle [i,j]:\{i,j\}\in E(G)\rangle$$ in the polynomial ring $S$. The binomial edge ideal was first introduced in \cite{BEIandConditionalDependance} and independently by \cite{GraphsandIdealsGeneratedbysome2-minor-Ohtani-Masahiro}. They proved that $J_G$ is radical by showing that the initial ideal of $J_G$ with respect to a monomial order is generated by squarefree monomials. They also describe the minimal primes of the binomial edge ideals combinatorially using the graph $G$. 

Let $c(G)$ denote the number of connected components of $G$. A vertex $v\in V(G)$ is called a \emph{cut vertex} if the graph $G\setminus v$ has more connected components than $G$, i.e., $c(G\setminus v)>c(G)$. A subset $T$ of $[n]$ is called a \emph{cut set} if $c(G\setminus T)>c(G\setminus(T\setminus \{t\}))$ for every $t\in T$. The set of all cut sets, including the empty set, is denoted by $\mathscr C(G)$. Given a cut set $T\in \mathscr C(G)$, let $$P_T(G)=\langle\cup_{t\in T}\{x_t,y_t\},J_{\Tilde{G}_1},\ldots,J_{\Tilde{G}_{c(G\setminus T)}}\rangle,$$ where $G_1,\ldots,G_{c(G\setminus T)}$ are the connected components of $G\setminus T$ and $\Tilde{G}_i$ is the complete graph on vertex set $V(G_i)$ for all $1\leq i\leq c(G\setminus T)$. The ideal $P_T(G)$ is a minimal prime of $J_G$, and every minimal prime of $J_G$ is of this form \cite{BEIandConditionalDependance}. Moreover, it admits the following primary decomposition:
$$J_G=\bigcap_{T\in \mathscr C(G)}P_T(G).$$

\section{$v$-number of block graphs}\label{sec: v-number of block graphs}

This section is devoted to computing the local $v$-number of binomial edge ideals of block graphs. We use the $\mathbb{N}^n$-grading on $S$ defined by $\deg(x_i)=e_i=\deg(y_i)$, where $e_i$ is the $i$-th standard basis vector. We call this \emph{column grading}, or \emph{binomial multigrading}. We work under this binomial multigrading, under which the binomial edge ideal is a homogeneous ideal. The following lemma uses the binomial multigrading and provides a lower bound for the local $v$-number of binomial edge ideals. 

\begin{lemma}\label{lemma: multidegree of f is divisible by internal vertices}
    Let $G$ be a block graph, $T\in \C(G)$, and suppose that $(J_G:f)=P_T(G)$ for a homogeneous element $f\in S$ of multidegree $\mu$. Then the following are true:
    \begin{enumerate}
    \item For each $v\in \iv(G\setminus T)$, the multidegree $e_v$ divides $\mu$.\label{mdeg is divisible by internal vertex}
    \item For each $t\in T$, there are nonadjacent vertices $u_t,v_t\in N_G(t)$ such that the multidegree $e_{u_t}+e_{v_t}$ divides $\mu$.\label{mdeg is divisible u_t and v_t}
    \end{enumerate}
\end{lemma}    
\begin{proof}
$(1)$ Let $v\in\iv(G\setminus T)$. Then there are nonadjacent vertices $v_1,v_2\in N_{G\setminus T}(v)$. Since $G$ is a block graph, and the vertices $v_1,v_2$ lie in different blocks, there is a unique shortest path between $v_1$ and $v_2$ through the vertex $v$. Moreover, $v_1$ and $v_2$ belong to the same connected component of $G\setminus T$. Therefore, $[v_1,v_2]\in P_T(G)$, and hence, $[v_1,v_2]f\in J_G$. This implies $f\in (J_G : [v_1,v_2])$. Note that 
\[
(J_G : [v_1,v_2])
=\bigcap_{\substack{U \in\mathscr{C}(G),\\
[v_1,v_2]\notin P_U(G)}}
P_U(G)=\langle x_v,y_v\rangle+J_{(G\setminus v)_{v_1,v_2}},
\]
where the last equality follows from \cite[Theorem 3.7]{HilbertFunctionof-BEI}. Set $(G\setminus v)_{v_1,v_2}=H$. Now, write $f$ as 
\[
f=rx_v+sy_v+\sum_{\substack{{\{i,j\}\in E(H)}}} r_{ij}[i,j].
\]
where $r,s,r_{ij}\in S$ for all $\{i,j\}\in E(H)$. We may assume that $r_{ij}=0$ for $\{i,j\}\in E(G)\setminus E(H)$ in the above expression. Thus, we have 
\[
f=rx_v+sy_v+\sum_{\{i,j\}\in E(H)\setminus E(G)} r_{ij}[i,j].
\]
We claim that at least one of $r$ and $s$ is nonzero. Suppose, to the contrary, that $r=s=0$. Then $f=\sum_{\{i,j\}\in E(H)\setminus E(G)} r_{ij}[i,j]$. Consequently, we get 
\[
P_T(G)=(J_G:f)\supset \bigcap_{\{i,j\}\in E(H)\setminus E(G)} (J_G:r_{ij}[i,j]).
\]
Since $P_T(G)$ is a prime ideal, there is $\{k,l\}\in E(H)\setminus E(G)$ such that $P_T(G)\supset (J_G:r_{kl}[k,l])$. Note that either $\{k,l\}\subset N_G(v_1)\setminus v$, or $\{k,l\}\subset N_G(v_2)\setminus v$. Without loss of generality, assume that $\{k,l\}\subset N_G(v_1)\setminus v$. Then $x_{v_1}[k,l]=x_k[v_1,l]+x_l[k,v_1]\in J_G$, and similarly $,y_{v_1}[k,l]\in J_G$. This implies that $x_{v_1}r_{kl}[k,l], y_{v_1}r_{kl}[k,l]\in J_G$, and consequently, $x_{v_1},y_{v_1}\in P_T(G)$. But $x_{v_1}, y_{v_1}\in P_T(G)$ only when $v_1\in T$, which is a contradiction. Hence, at least one of $r$ and $s$ is nonzero, proving the claim. Consequently, the multidegree $e_v$ divides $\mu$.

\noindent       
(2) For $t\in T$, $x_t\in P_T(G)=(J_G:f)$. So we have $x_t f\in J_G$, and hence $f\in (J_G:x_t)=J_{G_t}$, where the last equality follows from \cite[Proposition 3.1]{Ambhore-Saha-Sengupta-the-vnumber-of-BEI}. Therefore, we can write
\[
f=\sum_{\{i,j\}\in E(G_t)}s_{ij}[i,j],
\]
where $s_{ij}\in S$ for all $\{i,j\}\in E(G_t)$. Since $f\notin J_G$, and $E(G)\subseteq E(G_t)$, we may assume that $s_{ij}=0$ for $\{i,j\}\in E(G)$ in the above expression.  Since $f\neq 0$, $s_{kl}\neq 0$ for some $\{k,l\}\in E(G_t)\setminus E(G)$, which implies that $e_k+e_l$ divides $\mu$. By the definition of $G_t$, the vertices $k, l$ are nonadjacent neighbors of $t$ in $G$. We may therefore choose $\{u_t,v_t\}=\{k,l\}$ to get the desired conclusion.
\end{proof}  

We note that Lemma \ref{lemma: multidegree of f is divisible by internal vertices}\eqref{mdeg is divisible u_t and v_t} holds for any simple graph; its proof does not use the block graph assumption. The following remark ensures that $\deg(f)\geq 2|T|$ for suitable cut sets, providing a lower bound on the degree of $f$. 
\begin{remark}\label{rem: presence of 2|T| multidegrees}
    Let $G$ be a block graph and $T$ a cut set of $G$. Suppose $\dist(t,t')\geq 3$ for all $t,t'\in T$. Then it follows from Lemma \ref{lemma: multidegree of f is divisible by internal vertices}\eqref{mdeg is divisible u_t and v_t} that for $t,t'\in T$, we have four distinct multidegrees dividing $\mu$. Hence, we have $\deg(f)\geq 2|T|$. Further, if $G$ is a tree and $\dist(t,t')\neq 2$, then one can see that four distinct multidegrees divide $\mu$ for $t,t'\in T$. Therefore, we have $\deg(f)\geq 2|T|$. 
\end{remark}

We now recall some structural properties of cut sets and the primary decomposition of binomial edge ideals that will be required later. The binomial edge ideal $J_G$ is a radical ideal, and $J_G=\bigcap_{T\in \C(G)}P_T(G)$. Then for any $T\in \C(G)$, it follows from \cite[Exercise~1.12, Lemma~4.4, Proposition~1.11]{AtiyahMacdonald1969} that $(J_G:f)=P_T(G)$ for some $f\in S$ if and only if $f\notin P_T(G)$ and $f\in P_U(G)$ for every $U\in\mathscr{C}(G)\setminus\{T\}$. The next lemma follows directly from the cut-point property, so we
omit its proof.

\begin{lemma}\label{lemma: bigger cut sets}
Let $G$ be a graph, $U\in\mathscr{C}(G)$ and $T\subseteq U$. Then $U\setminus T\in\mathscr{C}(G\setminus T)$
and consequently $U\setminus T\subseteq\iv(G\setminus T)$.
\end{lemma}

\begin{lemma}\label{lem: binomial in P_U}
Let $G$ be a block graph, $t\in V(G)$ and $u,v\in N_G(t)$ with $\{u,v\}\notin E(G)$. For
every $U\subseteq V(G)$, we have $[u,v]\notin P_U(G)$ if and only if $t\in U$ and $u,v\notin U$.
\end{lemma}
\begin{proof}
    From the definition of $P_U(G)$, it follows that if $\{u,v\}\notin E(G)$, then $[u,v]\notin P_U(G)$ if and only if $u,v\notin U$ and $u,v$ are in different components of $G\setminus U$. Since $G$ is a block graph and $u,v\in N_G(t)$ with $\{u,v\}\notin E(G)$, the edges $\{u,t\}$ and $\{v,t\}$ are in different blocks of $G$. Consequently, the vertices $u,v$ are in different components of $G\setminus U$ if and only if $t\in U$ and $u,v\notin U$. This completes the proof.
\end{proof}
The following proposition provides an upper bound on the local $v$-number of the binomial edge ideal of block graphs. 
\begin{proposition}\label{prop: upper bound for local v-number of block graphs}
    Let $G$ be a block graph, and $T\in \C(G)$. For each $t\in T$, let $u_t, v_t\in N_G(t)\setminus T$ be two nonadjacent vertices. Set $W=\cup_{t\in T}\{u_t,v_t\}$, $D=\iv(G\setminus T)\setminus W$, and $f=\prod_{t\in T}[u_t, v_t]\prod_{v\in D}x_{v}$. Then $(J_G:f)=P_T(G)$. Consequently, 
    \[
    v_T(J_G)\leq |\iv(G\setminus T)|+2|T|-|\iv(G\setminus T)\cap W|
    \]
\end{proposition}

\begin{proof}
   Let $U\in \C(G)$. We claim that $f\notin P_U(G)$ if and only if $U=T$. From the construction of the element $f$, and since $P_U(G)$ is a prime ideal, it follows that $f\notin P_U$ if and only if
   \begin{enumerate}[label=(\alph*)]
       \item $[u_t, v_t]\notin P_U(G)$ for all $t\in T$, and
       \item  $x_v\notin P_U(G)$ for all $v\in D$.
   \end{enumerate}
 By Lemma~\ref{lem: binomial in P_U}, (a) holds if and only if $t\in U$ and $u_t, v_t\notin U$ for all $t\in T$, that is, $T\subseteq U$ and $W\cap U=\emptyset$. On the other hand, (b) holds if and only if $v\notin U$ for all $v\in D$, that is, $D\cap U=\emptyset$. Therefore, $f\notin P_U(G)$ if and only if $T\subseteq U$ and $(W\cup D)\cap U=\emptyset$. In particular, we have $f\notin P_T(G)$. Now, assume that $U\neq T$ and $T\subseteq U$ with $(W\cup D)\cap U=\emptyset$. Since $U\in \C(G)$ and $T\subseteq U$, Lemma~\ref{lemma: bigger cut sets} gives $U\setminus T\subseteq \iv(G\setminus T)\subseteq D\cup W$. Since $(D\cup W)\cap U=\emptyset$, this implies that $U\setminus T=\emptyset$, and consequently, $U=T$, a contradiction. Hence, we have $f\notin P_U(G)$ if and only if $U=T$. This proves that $(J_G:f)=P_T(G)$. 

    Finally, $\deg(f)=2|T|+|D|=2|T|+|\iv(G\setminus T)|-|\iv(G\setminus T)\cap W|$, and consequently,
    $ v_T(J_G)\leq |\iv(G\setminus T)|+2|T|-|\iv(G\setminus T)\cap W|$. Hence the statement follows.    
\end{proof}

Let $G$ be a block graph and $T\in \C(G)$ be a cut set of $G$. For $t\in T$, we set
\[
E(t)= N_G(t)\cap \iv(G\setminus T).
\]
Further, for $U\subseteq T$ and $t\in U$, we define the $U$-exclusive neighborhood of $t$ as 
\[
X(t,U)=E(t)\setminus \bigcup_{s\in U\setminus \{t\}} N_G(s)= E(t)\setminus \bigcup_{s\in U\setminus \{t\}} E(s)
\]
Let $\alpha(H)$ denote the independence number of a graph $H$. For $U\subseteq T$, let 
\[
U^*=\{t\in U : \alpha(G[X(t,U)])\geq 2\}.
\]
Put $U_0=T$ and for $k\geq 1$, set $U_{k+1}=U_k\setminus U_k^*$ for $k\geq 0$. If $U_k^{*}\neq \emptyset$, then $U_{k+1}\subsetneq U_k$. Since $T$ is a finite set, there is a smallest integer $m\geq 0$ such that $U_m^*=\emptyset$. We set $\widetilde{T}=U_m$. Every $t\in T\setminus \widetilde{T}$ lies in exactly one of the sets $U_0^*, U_1^*, \dots , U_{m-1}^*$, that is, $T\setminus \widetilde{T}=U_0^*\sqcup U_1^*\sqcup \cdots \sqcup U_{m-1}^*$.

For $t\in T\setminus \widetilde{T}=\cup_{k=0}^{m-1 }U_k^*$, say $t\in U_k^*$, choose nonadjacent vertices $u_t, v_t\in X(t, U_k)$ and put $L_t=\{u_t,v_t\}$. For $t\in \widetilde{T}$, put $L_T=\{w_t\}$, for some $w_t\in E(t)$ if $E(t)\neq \emptyset$. Otherwise, if $E(t)=\emptyset$, set $L_t=\emptyset$. With the notations and definitions introduced above, we have the following properties that are straightforward to verify:

\begin{lemma}\label{lem: properties of L_t}
With the notations above, we have the following:
    \begin{enumerate}
    \item The sets $L_t, t\in U_k^*, 0\leq k\leq m-1$ are pairwise disjoint.
    \item For $s\in \widetilde{T}$ and $t\in T\setminus \widetilde{T}$, we have $L_t\cap N_G(s)=\emptyset$.

    \item For any $s\in \widetilde{T}$, we have $\alpha(G[X(s,\widetilde{T})]\leq 1)$; that is, either $G[X(s,\widetilde{T})]$ is empty, or $G[X(s,\widetilde{T})]$ is a clique contained in a single block of $G$.
\end{enumerate}
\end{lemma}
\begin{proof}
    (1) and (2) follows from the construction of the sets $L_t$. Since $\widetilde{T}^*=U_m^*=\emptyset$, it follows that $\alpha(G[X(s,\widetilde{T})]\leq 1)$.
\end{proof}

Further, for $t\in \widetilde{T}$ we have $|L_t|\leq 1$. Since $t$ is a cut vertex in $G\setminus (T\setminus \{t\})$, there are two neighbors of $t$ which are not in $T$ and are in different components of $G\setminus T$. If $|L_t|=1$, we can choose one such vertex, say $z_t\in N_G(t)\setminus(T\cup L_t)$ such that $z_t$ and $w_t$ lie in two different components of $G\setminus T$. In that case, set $M_t=\{v_t\}$. If $L_t=\emptyset$, then we can choose two such vertices, say $z_t, z'_t\in  N_G(t)\setminus T$ in two different components of $G\setminus T$. In this case, we set $M_t=\{z_t,z'_t\}$. For $t\in T\setminus \widetilde{T}$, we set $M_t=\emptyset$.

Finally, set $Q_t=L_t\cup M_t$. Then by construction, $|Q_t|=2$ for all $t\in T$. Moreover, $Q_t\subseteq N_G(t)\setminus T$, and its two vertices are nonadjacent. We write $[Q_t]=[a,b]$ for $Q_t=\{a,b\}$. Moreover, set $W_T=\bigcup_{t\in T} Q_t$ and $D_T=\iv(G\setminus T)\setminus W_T$. We now consider the elements
\[
f_T=\prod_{t\in T}[Q_t], \qquad g_T=\prod_{v\in D_T}x_v
\]
Then the following lemma follows from Proposition \ref{prop: upper bound for local v-number of block graphs}.
\begin{lemma}\label{lem: new colon}
    Let $G$ be a block graph, and $T\in \C(G)$. Then, following the above notations and choices, we have 
    $(J_G:f_Tg_T)=P_T(G)$.
\end{lemma}

As a consequence, we get a more precise bound for the local $v$-numbers using the above constructions:
\begin{theorem}\label{thm: local v-number of block graphs}
    Let $G$ be a block graph, and $T\in \C(G)$. Then 
    \[
    v_T(J_G)\leq |\iv(G\setminus T)|+2|T|-|\bigcup_{t\in T}L_t|.
    \]
    Moreover, equality holds if $N_G(t)\cap N_G(t')=\emptyset$ for all $t\neq t'\in \widetilde{T}.$
\end{theorem}
\begin{proof}
By Lemma~\ref{lem: new colon}, $(J_G:f_Tg_T)=P_T(G)$ and $\deg(f_Tg_T)=|\iv(G\setminus T)|+2|T|-|\iv(G\setminus T)\cap W_T|$. Since $L_t\subseteq\iv(G\setminus T)\cap Q_t$ for every $t\in T$, we have
$\bigcup_{t\in T}L_t\subseteq\iv(G\setminus T)\cap W_T$, and hence
\[
v_T(J_G)\leq\deg(f_Tg_T)\leq|\iv(G\setminus T)|+2|T|-\Big|\bigcup_{t\in T}L_t\Big| .
\]

Assume now that $N_G(t)\cap N_G(t')=\emptyset$ for all distinct $t,t'\in\widetilde{T}$. Then by construction, the sets $L_t$, $t\in T$, are disjoint. As $|L_t|=2$ for $t\in T\setminus\widetilde{T}$, and $|L_t|=1$ for $t\in\widetilde{T}$ with $E(t)\neq\emptyset$, and   or $0$ if $t\in \widetilde{T}$ with $E(t)=\emptyset$. Then we have $2|T|-\Big|\bigcup_{t\in T}L_t\Big|= 2|\widetilde{T}|-\big|\{s\in\widetilde{T}:E(s)\neq\emptyset\}\big|$.

Let $f$ be a homogeneous polynomial with $(J_G:f)=P_T(G)$ and $\deg(f)=\mu$. By Lemma~\ref{lemma: multidegree of f is divisible by internal vertices}(1), $e_v\mid \mu$ for all $v\in\iv(G\setminus T)$. By Lemma~\ref{lemma: multidegree of f is divisible by internal vertices}(2), for each $s\in\widetilde{T}$, there are nonadjacent $a_s,b_s\in N_G(s)$ with $e_{a_s}, e_{a_s}\mid \mu$. By our assumption, $E(s)\cap N_G(s')=\emptyset$ for $s'\in\widetilde{T}\setminus\{s\}$, so $X(s,\widetilde{T})=E(s)$. Moreover, by Lemma~\ref{lem: properties of L_t}(3) we have $\alpha(G[E(s)])\leq1$. Since $\{a_s,b_s\}\cap\iv(G\setminus T)\subseteq E(s)$ is independent, exactly one of $a_s,b_s$ lies in $\iv(G\setminus T)$ if $E(s)\neq \emptyset$, and $\{a_s, b_s\}\cap \iv(G\setminus T)=\emptyset$ if $E(s)=\emptyset$. Hence we get $\big|\{a_s,b_s\}\setminus\iv(G\setminus T)\big|= 2-|L_s|$.

Again, the sets $\{a_s,b_s\}\subseteq N_G(s)$, $s\in\widetilde{T}$, are disjoint by the hypothesis that $N_G(t)\cap N_G(t')=\emptyset$ for all $t\neq t'\in \widetilde{T}$. Therefore $\operatorname{supp}(f)$ contains the disjoint union of $\iv(G\setminus T)$ and the sets $\{a_s,b_s\}\setminus\iv(G\setminus T)$, $s\in\widetilde{T}$. So we have
\begin{align*}
    \deg (f)&\geq|\operatorname{supp}\mu|\geq|\iv(G\setminus T)|+\sum_{s\in\widetilde{T}}\big(2-|L_s|\big)\\
    &=|\iv(G\setminus T)|+2|\widetilde{T}|-\big|\sum_{s\in\widetilde{T}}L_s \big|\\
    &=|\iv(G\setminus T)|+2|T|-\Big|\bigcup_{t\in T}L_t\Big|,
\end{align*}
as required.
\end{proof}
We illustrate the above construction and notation with an example. 
\begin{example}
Let $G$ be the graph shown in Figure \ref{fig: figure for construction}, and let $T=\{v_1,v_5,v_9,v_{10}\}$. Then $U_1=\{v_1\}, U_2=\{v_5\}$, and $\widetilde{T}=\{v_9,v_{10}\}$. For $v_1$ and $v_5$, we have $L_{v_1}=\{v_2,v_3\}$ and $L_{v_5}=\{v_4,v_6\}$. Now, we have $\widetilde{T}=\{v_9,v_{10}\}$. Notice that $E(v_9)=\emptyset$ and $E(v_{10})=\{v_{11}\}$. Therefore, we have $L_{v_9}=\emptyset$ and $L_{v_{10}}=\{v_{11}\}.$ Further, the sets $M_{v_9}=\{v_8,v_{13}\}$ or $\{v_{12},v_{13}\}$ and $M_{v_{10}}=\{v_{13}\}$. Let $M_{v_9}=\{v_8,v_{13}\}$. Then $Q_{v_9}=\{v_8,v_{13}\}$ and $Q_{v_{10}}=\{v_{11},v_{13}\}$. Thus, we have $$f_T=[v_2,v_3][v_4,v_6][v_8,v_{13}][v_{11},v_{13}].$$ Since $\iv(G\setminus T)=\{v_2,v_3,v_4,v_6,v_7,v_8,v_{11}\}$, we get $D_T=v_7$. Consequently, $g_T=x_{v_7}$. Therefore, by Theorem \ref{thm: local v-number of block graphs}, we obtain $v_T(G)\leq 10.$
    \begin{figure}[h]
        \centering
        \centering
    \begin{tikzpicture}[scale=0.5, every node/.style={font=\small},
    line cap=round, line join=round, line width=0.8pt]
    \tikzstyle{vertex}=[circle, fill=black, minimum size=4pt, inner sep=0pt]
 \draw (0,2)--(0,0);
\draw (0,2)--(-2,1);
\draw (-2,1)--(0,0);
\draw (0,2)--(2,2);
\draw (2,2)--(2,4);
\draw (2,4)--(0,2);
\draw (2,2)--(4,2);
\draw (4,2)--(4,4);
\draw (4,4)--(2,2);
\draw (4,2)--(6,2);
\draw (6,2)--(6,4);
\draw (6,4)--(4,2);
\draw (0,0)--(2,0);
\draw (2,0)--(2,-2);
\draw (2,-2)--(0,0);
\draw (2,0)--(4,0);
\draw (4,0)--(4,-2);
\draw (4,-2)--(2,0);
\draw (4,0)--(6,0);
\draw (6,0)--(6,-2);
\draw (6,-2)--(4,0);
\draw (-2,1)--(-2,3);
\draw (-2,3)--(-0.62,4);
\draw (-2,3)--(-3.44,3.9);
\draw (-2,1)--(-2,-1);
\draw (-2,-1)--(-0.66,-1.98);
\draw (-2,-1)--(-3.28,-2);
\draw (6,0)--(8,0);
\draw (6,2)--(8,2);
\fill (8,2) circle (2pt);
\fill (8,0) circle (2pt);
\fill (0,2) circle (2pt);
\fill (0,0) circle (2pt);
\fill (-2,1) circle (2pt);
\fill (2,2) circle (2pt);
\fill (2,4) circle (2pt);
\fill (4,2) circle (2pt);
\fill (4,4) circle (2pt);
\fill (6,2) circle (2pt);
\fill (6,4) circle (2pt);
\fill (2,0) circle (2pt);
\fill (2,-2) circle (2pt);
\fill (4,0) circle (2pt);
\fill (4,-2) circle (2pt);
\fill (6,0) circle (2pt);
\fill (6,-2) circle (2pt);
\fill (-2,3) circle (2pt);
\fill (-0.62,4) circle (2pt);
\fill (-3.44,3.9) circle (2pt);
\fill (-2,-1) circle (2pt);
\fill (-0.66,-1.98) circle (2pt);
\fill (-3.28,-2) circle (2pt);
\node[above] at (0,2) {$v_4$};
\node[left] at (-2,1) {$v_1$};
\node[left] at (-2,3) {$v_3$};
\node[left] at (-2,-1) {$v_2$};
\node[below] at (2,2) {$v_5$};
\node[below] at (4,2) {$v_6$};
\node[below] at (6,2) {$v_7$};
\node[above] at (2,0) {$v_9$};
\node[below] at (2,-2) {$v_{12}$};
\node[below] at (4,-2) {$v_{13}$};
\node[left,below] at (0,0) {$v_8$};
\node[above] at (4,0) {$v_{10}$};
\node[above] at (6,0) {$v_{11}$};
\end{tikzpicture}
        \caption{}
        \label{fig: figure for construction}
    \end{figure}
\end{example}
The hypothesis of Theorem \ref{thm: local v-number of block graphs} for the equality cannot, in general, be dropped. This is illustrated in the following example. 
\begin{example}
    Let $G$ be a graph shown in Figure \ref{fig:intersection condition is necessary}, and let $T=\{v,w\}.$ Then $G\setminus T$ has only one internal vertex, namely $\{u\}$. Notice that $u\in N_G(v)\cap N_G(w)$. Further, following the notation and construction above, we have $E(v)=E(w)=\emptyset$ and consequently, $|L_v|=|L_w|=0$. Therefore $\iv(G\setminus T)+2|T|-|\cup _{t\in T}L_t|=5$, while if we consider $f=[u,w_1][u,v_1]$, then it can be verified that $J_G:f=P_T(G)$. Hence $v_T(G)\leq 4$.
\end{example} 

\begin{figure}
    \centering
    \begin{tikzpicture}[scale=0.5, every node/.style={font=\small},
    line cap=round, line join=round, line width=0.8pt]
    \tikzstyle{vertex}=[circle, fill=black, minimum size=4pt, inner sep=0pt]
\draw (0,0)--(2,2);
\draw (2,2)--(4,0);
\draw (4,0)--(2,-2);
\draw (2,-2)--(0,0);
\draw (0,0)--(4,0);
\draw (2,2)--(2,-2);
\draw (0,0)--(0,-2);
\draw (0,-2)--(-2,-2);
\draw (-2,-2)--(0,0);
\draw (0,0)--(0,2);
\draw (0,0)--(-2,2);
\draw (-2,2)--(0,2);
\draw (0,2)--(-2,4);
\draw (-2,2)--(-4,4);
\fill (0,0) circle (2pt);
\fill (2,2) circle (2pt);
\fill (4,0) circle (2pt);
\fill (2,-2) circle (2pt);
\fill (0,-2) circle (2pt);
\fill (-2,-2) circle (2pt);
\fill (0,2) circle (2pt);
\fill (-2,2) circle (2pt);
\fill (-2,4) circle (2pt);
\fill (-4,4) circle (2pt);
\node[below left] at (-2,2) {$v$};
\node[below right] at (0,2) {$w$};
\node[ left] at (0,0) {$u$};
\node[left] at (-2,4) {$v_1$};
\node[left] at (-4,4) {$w_1$};
\vspace{3pt}
\end{tikzpicture}
    \caption{}
    \label{fig:intersection condition is necessary}
\end{figure}
\section{$v$-number, regularity and multiplicity} \label{sec: the pair}

In this section, we study Question~\ref{queestion about pairs} for block graphs. The construction below gives a family in which the $v$-number remains fixed while the regularity varies. It is also used to prescribe the multiplicity. We begin with the formal definition of the regularity and multiplicity. 

Let $R=\K[z_1,\ldots,z_n]$ be a standard graded polynomial ring over a field $\K$, i.e., $\deg(z_i)=1$ for $1\leq i\leq n$. Let $I$ be a homogeneous ideal in $R$. The Castelnuovo-Mumford regularity (simply regularity) of $R/I$ is denoted and defined as \[
	\reg(R/I):=\sup\{j-i \mid \dim_{\K}(\Tor_i^R(R/I,\K)_j)\neq 0\}.
	\]
The \emph{Hilbert Series} of $R/I$ is
    \[
    \hs(R/I,t):=\sum_{j\in \mathbb{N}}\dim_{\K}((R/I)_j)t^j.
    \]
    A classical theorem of Hilbert-Serre provides a reduced form of the Hilbert series
    \[
    \hs(R/I,t)=\frac{Q(t)}{(1-t)^d},
    \]
    where $Q(t)\in \mathbb{Z}[t]$ is a polynomial with $Q(1)\geq 1$ and $d=\dim(R/I)$. The integer $Q(1)$ is known as the  \emph{multiplicity} of $R/I$, denoted by $e(R/I)$.

Now, we construct a family of graphs required for subsequent results. For integers $m\geq 2, i\geq 1$, and $\ell\geq 0$, and $n_j\geq 2$ for $1\leq j\leq \ell$, let $\mathcal{G}_{m,\ell}^{i}(n_1,\ldots,n_\ell)$ denote the class of graphs constructed as follows. Consider the complete graph $K_m$ on $m$ vertices, and attach at least $i$ whiskers to each of the vertices of $K_m$. Choose a pendant vertex $w$ of the resulting graph. For each $1\leq j\leq \ell$, consider complete graphs $K_{n_j}$ and take the clique sum of $K_{n_j}, 1\leq j\leq \ell$ with the previously constructed whiskered graph at the vertex $w$. That is, one vertex of each $K_{n_j}$ is identified with the vertex $w$. Thus any graph $G\in \mathcal{G}_{m,\ell}^{i}(n_1,\ldots,n_\ell)$ is of the form
\[
G= W^{i}(K_m)\cup_w K_{n_1}\cup_w\cdots\cup_w K_{n_l},
\]
where $W^{i}(K_m)$ is a graph obtained by attaching at least $i$-many whiskers to each vertex of $K_m$. When $\ell=0$, we simply write $\mathcal{G}_{m,0}^{i}$. 

The following result is a slightly modified version of \cite[Lemma 3.2]{Application-of-Betti-splittings-to-the-reg-BEI-Kumar-Kushwaha}, and it is used to compute the regularity of $G\in \mathcal{G}_{m,\ell}^{i}(n_1,\ldots,n_\ell)$. The proofs follow identically to the original arguments and are thus omitted for brevity, and
we have the following:
\begin{lemma}\cite[Lemma 3.2]{Application-of-Betti-splittings-to-the-reg-BEI-Kumar-Kushwaha}\label{lemma: regularity of graph by attaching clique and whiskers and a free vertex}
    Let $G$ be a graph and $v\in V(G)$ be a free vertex. For $s\geq 1$ and $t\geq 2$, denote $G_{s,t}^v=G\cup_vK_t\cup_v\underbrace{K_2\cup_v\cdots \cup_vK_2}_{s\text{ times}}$. Then 
    $$\reg(S/J_{G_{s,t}^v})=1+\reg(S/J_{(G_{s-1,t}^v)_v}).$$
\end{lemma}

The following lemma computes the invariants of graphs in the family $\mathcal{G}^{i}_{m,\ell}(n_1,\ldots,n_\ell)$ which are needed for the main result.

\begin{lemma}\label{lemma: graph construction}
    Let $G\in \mathcal{G}^{i}_{m,\ell}(n_1,\ldots,n_\ell)$. Then the following hold:
    \begin{enumerate}
        \item If $i\geq 2$, then  $v(J_{G})=m$. \label{graph construction for v-number}
        \item If $i\geq 2$ and $n_{j}\geq 3$ for all $1\leq j\leq \ell$, then  $\reg(S/J_{G})=m+l+1$. \label{graph construction for reg}
        \item If $\ell =1$ and $i\geq 4$, then  $e(S/J_{G})=n_1$. \label{graph construction for multiplicity}
    \end{enumerate}
\end{lemma}
\begin{proof}
    (1) Let $G\in \mathcal{G}^{i}_{m,\ell}(n_1,\ldots,n_\ell)$, where $i\geq 2$. Let $T\subseteq V(G)$ be a cut set, and a polynomial $f$ with $\mdeg(f)=\mu$ such that $(J_G:f)=P_T(G)$ and $\deg(f)=v_T(G)$. In the construction of $G$, let $u$ be the vertex of $K_m$ which is adjacent to $w$.

    By Lemma~\ref{lemma: multidegree of f is divisible by internal vertices}(2), for each $t\in T$, there are nonadjacent vertices $u_t, v_t\in N_G(t)$ such that the multidegree $e_{u_t}+e_{v_t}\mid \mu$. We set $A=\iv(G\setminus T)$, and $B=\bigcup_{t\in T}\{u_t, v_t\}$. Then $e_a\mid \mu$ for any $a\in A$. Consequently, we have $\deg(f)\geq |A|+|B\setminus A|$. Based on the choice of the graph $G$, we now estimate this sum. Since $T$ is a cut set of $G$, it follows that $T\subseteq V(K_m)\cup \{w\}$, as the rest of the vertices of $G$ are free. We consider the following cases:
    \begin{enumerate}
        \item Assume that $\ell =0$. Then the vertex $w$ is a free vertex, and so $|A|= m- |T|$. Moreover, since $i\geq 2$, in the worst possible case for the choice of the set $B$, for $t\in T\subseteq V(K_m)$, one takes $u_t\in V(K_m)$, and takes $v_t$ to be one of the pendant vertices attached to $t$. In this case, we have $|B\setminus A|\geq |T|$. Thus, $|A|+|B\setminus A|\geq m$.

        \item Assume that $\ell =1$. Then $w\in \iv(G)$, and hence $|\iv(G)|=m+1$. If $w\notin T$, then $T\subseteq V(K_m)$. Further, if $v\in T$, then since $\ell =1$, $w$ is not an internal vertex of $G\setminus T$, and the rest of the vertices of $V(K_m)\setminus T$ are internal vertices of $G\setminus T$. Thus, it follows that $|A|=|\iv(G\setminus T)|=m+1-|T|-1=m-|T|$. Now, by the same argument as above, we have $|B\setminus A|\geq |T|$. Therefore, $|A|+|B\setminus A|\geq m$. Now, if $v\notin T$, then $|\iv(G\setminus T)|=m+1-|T|$, and by similar arguments, $|B\setminus A|\geq |T|$. Thus, $|A|+|B\setminus A|\geq m+1>m$.
        
        On the other hand, assume that $w\in T$. Then we must have $v\notin T$, as otherwise, since $\ell =1$, in $G\setminus v$, the vertex $w$ is a free vertex, contradicting the assumption that $T$ is a cut set of $G$. Then again, we have $|A|=m+1-|T|$, and $|B\setminus A|\geq |T|$. So we have $|A|+|B\setminus A|\geq m+1>m$.

        \item Assume that $\ell\geq 2$. In this case, $|\iv(G)|=m+1$, and the only difference from the previous case is that $v\in T$. So we will only treat this case; the other cases are similar to the previous case. If $w\notin T$, then $w$ is an internal vertex of $G\setminus T$, and thus, $|A|=m+1-|T|$. By a similar argument, $|B|\geq |T|$, and thus $|A|+|B\setminus A|\geq m+1>m$. 

        If $w\in T$, then for the worst-case scenario, whenever $t\neq w\in T$, we can similarly choose $u_t\in V(K_m)$, and $v_t$ to be one of the pendant vertices attached to $t$. For $t=w$, and since $\ell \geq 2$ we can choose two nonadjacent free vertices from $K_{n_1}$ and $K_{n_2}$. This gives that $|B\setminus A|\geq |T|-1$, and hence, $|A|+|B\setminus A|\geq m+1-|T|+|T|-1=m$.      
    \end{enumerate}
    Therefore, in each case we have $|A|+|B\setminus A|\geq m$, and thus, $v_{T}(J_G)=\deg(f)\geq m.$ As $T$ was arbitrary, we obtain $v(J_G)\geq m$.

    For the upper bound, we produce a cut set $T$ of $G$ with $v_T(G)=m$. If $l\leq 1$, then take $T=\widetilde{T}=\{v\}$. In this case, $|L_v|=1$ and $|\iv(G\setminus T)|=m-1$. If $l\geq 2$, take $T=\{v\}$. In this case, $|L_v|=2$ and $|\iv(G\setminus T)|=m$. Therefore, in each of the cases, it follows from Theorem \ref{thm: local v-number of block graphs} that $v_T(G)=m.$

\noindent
(2)
Let $G\in \mathcal{G}_{m,\ell}^{i}(n_1,\ldots,n_\ell)$, and $v_1,\ldots,v_m$ be vertices of $K_m$. Assume that $v_m$ is the adjacent vertex to $w$. If $\ell=0$, the assertion follows from the repeated use of Lemma \ref{lemma: regularity of graph by attaching clique and whiskers and a free vertex} and the fact that $\reg(S/K_n)=1$ for $n\geq 2$. Now, let $l\geq 2$. Then, Lemma \ref{lemma: regularity of graph by attaching clique and whiskers and a free vertex} applied recursively for vertices $v_1,\ldots,v_{m-1}$ and $v_m$ gives $$\reg(S/J_{G})=m+\reg(S/J_{G'}),$$ where $G'=K_q\cup_wK_{n_1}\cup_w\cdots\cup_w K_{n_l}$ for some $q\geq 2m$. It follows from \cite[Lemma 3.6]{Application-of-Betti-splittings-to-the-reg-BEI-Kumar-Kushwaha} that $\reg(S/J_{G'})=l+1$, and hence the result follows. 

\noindent
$(3)$ Since every vertex of $K_m$ has at least three pendant vertices, by repeated application of  \cite[Theorem 3.3]{KKP-Hilbert-coefficients-regularity-BEI}, it follows that $e(S/J_G)=e(S/J_{G\setminus V(K_m)})=e(S/J_{K_{n_1}})=n_1$.
\end{proof}

In \cite{Dey-Jayanthan-Saha-On-the-vnumberof-BEI-of-some-classes-of-graphs}, the authors proved that every pair $(\nu,r)$ with $\nu\geq 1$ and $r\geq 2\nu$ can be realized by a connected graph~\cite[Corollary~5.9]{Dey-Jayanthan-Saha-On-the-vnumberof-BEI-of-some-classes-of-graphs}, that is, there is a connected graph $G$ such that $\nu=v(J_G)$ and $r=\reg(S/J_G)$. They also observed that $C_4$ realizes the pair $(2,2)$, which led them to ask whether every pair with $2\leq \nu\leq r$ can be realized \cite[Question~5.10]{Dey-Jayanthan-Saha-On-the-vnumberof-BEI-of-some-classes-of-graphs}. We address this question affirmatively for the range $2\leq\nu<r$.

\begin{corollary}\label{cor: graphs for v-number and reg}
    For every pair of integers $2\leq \nu<r$, there exists a connected block graph $G$ such that $v(J_G)=\nu$ and $\reg(S/J_G)=r$.
\end{corollary}
\begin{proof}
    Set $\ell=r-\nu-1, m=\mu$, and $i\geq 2$ with $n_j\geq 3$ for all $1\leq j\leq \ell$. Then for any $G\in \mathcal{G}_{m,\ell}^{i}(n_1,\ldots,n_\ell)$, Lemma \ref{lemma: graph construction} gives $v(J_G)=\nu$ and $\reg(S/J_G)=\nu+\ell+1=r$. 
\end{proof}

The preceding corollary realizes every pair $(\nu,r)$ with $2\leq \nu<r$ by a connected block graph. It follows from \cite[Corollary 3.9]{BEI-of--generalized-block-graphs-Arvind-Kumar} and \cite[Theorem 3.6]{Ambhore-Saha-Sengupta-the-vnumber-of-BEI} that $v(J_G)<\reg(S/J_G)$ for all the block graphs $G$. Thus, the remaining case can not be attained by the class of block graphs. Note that $v(J_{C_4})=\reg(S/J_{C_4})=2$ and $v(J_{C_5})=\reg(S/J_{C_5})=3$. Every integer $\nu\geq2$ can be written as $\nu=2a+3b$ for some nonnegative integers $a$ and $b$. Thus, if $G$ is the disjoint union of $a$ copies of $C_4$ and $b$ copies of $C_5$, additivity of the $v$-number~\cite[Corollary~3.12]{Ambhore-Saha-Sengupta-the-vnumber-of-BEI} and regularity over disjoint unions gives $v(J_G)=\reg(S/J_G)=\nu$. Indeed, this construction does not produce a connected graph. Hence it remains natural to ask whether, for every $\nu\geq2$, there exists a connected graph $G$ with
$v(J_G)=\reg(S/J_G)=\nu$.

In~\cite{KKP-Hilbert-coefficients-regularity-BEI}, we constructed block graphs with prescribed regularity and multiplicity. As a consequence of Lemma \ref{lemma: graph construction}, we can give a corresponding existence result for the $v$-number and multiplicity.

\begin{corollary}\label{cor: graphs for v-number and multiplicity}
    For every pair of positive integers $(\nu,s)$, there exists a connected block graph $G$ such that
    $v(J_G)=\nu$ and $e(S/J_G)=s$.
\end{corollary}

\begin{proof}
    First, let us suppose that $\nu=1$, and let $G=\{w\}*(K_s\sqcup 3K_1)$. This is a connected block graph. Then by, \cite[Theorem~3.20]{Ambhore-Saha-Sengupta-the-vnumber-of-BEI} we have $v(J_G)=1$. Moreover, the free-clique degree of the vertex $w$ is four. Hence \cite[Theorem~3.3]{KKP-Hilbert-coefficients-regularity-BEI}
    yields $e(S/J_G)=e(S/J_{G\setminus w})=e(S/J_{K_s})=s$.

    Now suppose that $\nu\geq2$. If $s\geq2$, choose
    $G\in\mathcal{G}^{4}_{\nu,1}(s)$. By Lemma~\ref{lemma: graph construction}\eqref{graph construction for v-number} and \eqref{graph construction for multiplicity}, we have $v(J_G)=\nu$ and $e(S/J_G)=s$. Finally, assume that $s=1$. Let $G$ be the graph obtained by attaching four whiskers to each one of the vertices in $K_{\nu}$. Then, obtain $G$ from $K_\nu$ by attaching four whiskers to each vertex. Then Lemma~\ref{lemma: graph construction}    \eqref{graph construction for v-number} gives $v(J_G)=\nu$. Finally, successively applying \cite[Theorem~3.3]{KKP-Hilbert-coefficients-regularity-BEI} we get $e(S/J_G)=1$.
\end{proof}
\section*{acknowledgments}
The second author is supported by the Indian Institute of Technology Jammu, under the seed grant (SGT-100079).
\section*{use of ai declaration}
All the results presented in this paper have been obtained independently by the authors, without the use of artificial intelligence
\subsection*{Data availability statement} Data sharing is not applicable to this article as no new data were created or analyzed in this study.
\subsection*{Conflict of interest} The authors declare that they have no known competing financial interests or personal relationships that could have appeared to influence the work reported in this paper.
\bibliographystyle{plain}
	\bibliography{ref.bib}
\end{document}